\documentclass{amsart}

\usepackage[T1]{fontenc}
\usepackage[utf8]{inputenc}
\usepackage{amsmath,amssymb,amsthm,mathtools}
\usepackage{booktabs}
\usepackage{geometry}
\usepackage[colorlinks=true,linkcolor=blue,citecolor=blue,urlcolor=blue]{hyperref}

\numberwithin{equation}{section}
\newtheorem{theorem}[equation]{Theorem}
\newtheorem{proposition}[equation]{Proposition}
\newtheorem{lemma}[equation]{Lemma}
\newtheorem{corollary}[equation]{Corollary}
\theoremstyle{definition}
\newtheorem{definition}[equation]{Definition}
\newtheorem{remark}[equation]{Remark}

\newcommand{\Z}{\mathbb Z}
\newcommand{\Q}{\mathbb Q}
\newcommand{\F}{\mathbb F}
\newcommand{\A}{\mathbb A}
\newcommand{\cB}{\mathcal B}

\newcommand{\rank}{\operatorname{rank}}
\newcommand{\ord}{\operatorname{ord}}
\newcommand{\val}{\operatorname{val}}

\newcommand{\Res}{\operatorname{Res}}

\title[Density of generators with simple HNF]{Density of Generators of Principal Ideals
with Simple Hermite Normal Form}
\author{Yupeng Jiang}
\address{School of Cyber Science and Technology, Beihang University,
Beijing 100191, China}
\email{jiangyupeng@amss.ac.cn}

\author{Renzhang Liu}
\address{Academy of Mathematics and Systems Science,
Chinese Academy of Sciences, Beijing 100190, China}
\email{liurenzhang@amss.ac.cn}

\author{Chang Lv}
\thanks{Chang Lv is the corresponding author.}
\address{School of Mathematics, Renmin University of China,
No. 59, Zhongguancun Street, Haidian District, Beijing 100872, China}
\email{lvchang@amss.ac.cn}

\author{Yanbin Pan}
\address{State Key Laboratory of Mathematical Sciences,
Academy of Mathematics and Systems Science, Chinese Academy of Sciences,
Beijing 100190, China}
\email{panyanbin@amss.ac.cn}

\subjclass[2020]{Primary 11R45; Secondary 11R18, 11R42, 11N36, 11H06}
\keywords{Hermite normal form, principal ideal lattice, natural density,
monogenic order, cyclotomic field, Euler product, Dedekind zeta function}
\date{\today}

\begin{document}

\begin{abstract}
For a monic irreducible \(f\in\Z[x]\), we compute the density of generators
in coefficient boxes for which the principal ideal in \(\Z[x]/(f)\) has
simple Hermite normal form.  The density is a positive, absolutely convergent
Euler product with explicit factors determined by the factorization of \(f\)
modulo each prime.  For cyclotomic \(f\), we express the density in terms of
a Dedekind zeta residue.
\end{abstract}

\maketitle

\section{Introduction}

For a full-rank sublattice \(L\subseteq\Z^d\), we use the row convention for
Hermite normal form (HNF).  Thus its HNF is lower triangular.  We call it
\emph{simple} if all diagonal entries except possibly the first are equal to
\(1\).  Equivalently, \(\Z^d/L\) is generated by the class of the first standard
basis vector (Lemma~\ref{lem:simple-cyclic}).

Fix a monic irreducible polynomial \(f\in\Z[x]\) of degree \(d\) and put
\(R=\Z[x]/(f)\).  For
\[
  \mathbf a=(a_0,\ldots,a_{d-1})\in\Z^d,
  \qquad g_{\mathbf a}=\sum_{i=0}^{d-1}a_i x^i\in R,
\]
the coefficient embedding identifies the principal ideal \((g_{\mathbf a})\)
with a lattice \(L_{g_{\mathbf a}}\subseteq\Z^d\) in the power basis
\(1,x,\ldots,x^{d-1}\).  It has full rank when \(\mathbf a\ne0\).
For each positive integer \(X\), set
\[
  \cB_X=\{\mathbf a\in\Z^d: |a_i|\leq X\text{ for every }i\}.
\]
Our density is the limit, when it exists,
\[
 \rho_f=\lim_{X\to\infty}
 \frac{\#\{\mathbf a\in\cB_X\setminus\{0\}:
       \operatorname{HNF}(L_{g_{\mathbf a}})\text{ is simple}\}}
      {(2X+1)^d-1}.
\]
Each generator in the box is counted once, so two generators of the same
ideal contribute separately.

Welsh~\cite{Welsh2022} described the ideals \(I\) of a monogenic order \(R\)
for which \(R/I\) is cyclic as an additive group.  Those of index \(n\)
correspond to the roots of \(f\) modulo \(n\).  In the ring of integers of a
number field, C.~Wang~\cite[Theorem~2]{Wang2023} characterized these
degree-one ideals by their prime ideal factorizations.
In the cyclotomic case \(f=x^d+1\) with \(d\) a power of two, Zhang, Liu and
Lin~\cite{ZhangLiuLin2017} gave a criterion for a principal ideal to have
simple HNF and reported the frequency in their experiments.  Scholl and
Smart~\cite{SchollSmart2011} studied key generation over arbitrary
cyclotomic fields.

Maze~\cite[Proposition~6]{Maze2011}
varied the entries of an integer matrix independently in a box.  Hu, Pan,
Liu and Chen~\cite{HuPanLiuChen2016} counted HNFs of bounded determinant.
Here the \(d\) coefficients of \(g\) determine its entire multiplication matrix.
For \(d\geq2\), the local criterion in Theorem~\ref{thm:criterion} says that
the simple HNF condition is equivalent to the \((d-1)\)-minors of this matrix
having greatest common divisor \(1\).  As polynomials in the coefficients of
\(g\), the nonzero minors have no common irreducible factor over \(\Q\), by
Lemma~\ref{lem:bad-locus}.  Thus the existence of the density and its
factorization into local probabilities also follow from the polynomial
gcd theorem of Wang and Stanley~\cite[Theorem~2.6]{WangStanley2017}.

We compute the local factors explicitly, including at primes where
\(\overline f\) has repeated factors.  In the cyclotomic case, we relate
the density to the residue of the Dedekind zeta function.

For a prime \(p\), write \(\overline h\) for the reduction of a polynomial
\(h\in\Z[x]\) modulo \(p\).  Write
\[
 \overline f=\prod_{i=1}^{s_p}q_{p,i}^{e_{p,i}},
 \qquad r_{p,i}=\deg q_{p,i},
\]
where the \(q_{p,i}\) are distinct monic irreducible polynomials in \(\F_p[x]\)
and \(e_{p,i}\geq1\).  Set
\[
 \begin{aligned}
 u_p(f)&=\#\{i:r_{p,i}=1,\ e_{p,i}=1\},\\
 v_p(f)&=\#\{i:r_{p,i}=1,\ e_{p,i}\geq2\},\\
 \alpha_p(f)&=\left(1+\frac{u_p(f)}{p-1}+\frac{v_p(f)}{p}\right)
              \prod_{i=1}^{s_p}(1-p^{-r_{p,i}}).
 \end{aligned}
\]
All polynomial gcds over a field are taken to be monic.
For \(m\geq1\), let \(\Phi_m\) be the \(m\)th cyclotomic polynomial,
\(\varphi\) Euler's totient function, \(\zeta_m\) a primitive \(m\)th root of
unity, and \(K_m=\Q(\zeta_m)\).  Write \(\zeta_{K_m}(s)\) and \(\zeta(s)\)
for the Dedekind and Riemann zeta functions, respectively.  Define
\[
 \begin{aligned}
 R_m&=\prod_{p\mid m}\left(1+\frac{u_p(\Phi_m)}{p-1}
                               +\frac{v_p(\Phi_m)}{p}\right),\\
 H_m(s)&=\prod_{\substack{p\nmid m\\p\equiv1\pmod m}}
               \left(1+\frac{\varphi(m)}{p^s-1}\right),\\
 \mathcal A_m(s)&=\frac{H_m(s)}{\zeta(s)}
             \qquad (\operatorname{Re}s>1).
 \end{aligned}
\]
Here and below products indexed by \(p\) are over rational primes, and
\(\Res_{s=1}\) denotes the residue at \(s=1\).

Our main theorem is the following.

\begin{theorem}\label{thm:main}
Let \(f\in\Z[x]\) be monic and irreducible.  For \(0\ne g\in R\),
represented by its polynomial of degree less than \(d=\deg f\),
\[
 L_g\text{ has simple HNF}
 \quad\Longleftrightarrow\quad
 \deg\gcd(\overline f,\overline g)\leq1
 \quad\text{for every prime }p.
\]
The density \(\rho_f\) exists and is given by the absolutely convergent product
\[
 \rho_f=\prod_p\alpha_p(f)>0.
\]
If \(f=\Phi_m\), the local factors are given explicitly by
\eqref{eq:alpha-cyclo}, and \(\mathcal A_m(s)\) extends holomorphically to a
neighborhood of \(s=1\), with
\[
 \rho_{\Phi_m}=\frac{R_m\mathcal A_m(1)}
 {\Res_{s=1}\zeta_{K_m}(s)}.
\]
\end{theorem}

The three assertions are proved in Theorem~\ref{thm:criterion},
Proposition~\ref{prop:general-local} and Theorem~\ref{thm:general-density},
and Theorem~\ref{thm:dedekind-zeta-density}, respectively. The cyclotomic
local factors are computed in Proposition~\ref{prop:cyclo-local}; see also
Corollary~\ref{cor:cyclo-density}.

Section~\ref{sec:criterion} proves the local criterion, and
Section~\ref{sec:local} computes its probability at each prime.
Section~\ref{sec:global} uses Poonen's sieve to prove the density formula.
Section~\ref{sec:dedekind-zeta} proves the cyclotomic residue formula, and
Section~\ref{sec:numerics} gives examples and numerical bounds.

\section{The algebraic criterion}\label{sec:criterion}

\subsection{Row HNF and ideal lattices}

\begin{definition}
A nonsingular matrix \(H=(h_{ij})\in\Z^{d\times d}\) is in \emph{row Hermite
normal form} if
\begin{enumerate}
  \item \(h_{ii}>0\) for \(1\leq i\leq d\);
  \item \(h_{ij}=0\) whenever \(i<j\);
  \item \(0\leq h_{ij}<h_{jj}\) whenever \(i>j\).
\end{enumerate}
It is \emph{simple} if \(h_{ii}=1\) for \(2\leq i\leq d\).
\end{definition}

Every full-rank sublattice of \(\Z^d\) has a unique row HNF basis.  Equivalently,
if \(B\in\Z^{d\times d}\) is nonsingular, there is a unique unimodular \(U\) for which
\(UB\) is in row HNF.

For \(g\in R\), let \(M_g\) be the matrix whose rows are the coefficient vectors
of \(g,xg,\ldots,x^{d-1}g\) in the power basis.  Its row lattice is \(L_g\).
For \(g\ne0\), Proposition~\ref{prop:full-rank} implies that \(M_g\) is
nonsingular.  Hence, writing \(H\) for its row HNF, we have
\[
 H=UM_g,\qquad U\in\operatorname{GL}_d(\Z).
\]
For every prime \(p\), \(\det\overline U=\pm1\) in \(\F_p\), so
\[
 \overline H=\overline U\,\overline{M_g},\qquad
 \rank_{\F_p}(\overline H)=\rank_{\F_p}(\overline{M_g}).
\]

\begin{proposition}\label{prop:full-rank}
If \(0\ne g\in R\), then \(L_g\) has full rank.
\end{proposition}

\begin{proof}
Since \(f\) is monic, division by \(f\) gives
\((f)\Q[x]\cap\Z[x]=(f)\Z[x]\).  Thus the natural map
\[
 R=\Z[x]/(f)\hookrightarrow K=\Q[x]/(f)
\]
is injective.  By Gauss's lemma, \(f\) is irreducible over \(\Q\), so \(K\) is
a field.  For \(g\ne0\), multiplication by \(g\) on \(K\) has inverse
multiplication by \(g^{-1}\).  Hence \(\det M_g\ne0\) and
\(\rank_{\Z}L_g=d\).
\end{proof}

\subsection{Simple HNF as a cyclicity condition}

Write \(e_1,\ldots,e_d\) for the standard row vectors of \(\Z^d\).

\begin{lemma}\label{lem:simple-cyclic}
Let \(L\subseteq\Z^d\) be full rank, and let \(H\) be its row HNF.  Then \(H\) is
simple if and only if the finite abelian group \(\Z^d/L\) is generated by the
class of \(e_1\).
\end{lemma}

\begin{proof}
Suppose first that \(H\) is simple.  Writing \(\widetilde e_i\) for the class of \(e_i\) in \(\Z^d/L\), the
\(i\)th row gives
\[
 \widetilde e_i=-\sum_{j<i}h_{ij}\widetilde e_j\qquad(2\leq i\leq d).
\]
By induction, \(\Z^d/L=\Z\widetilde e_1\).

Conversely, suppose that \(\Z^d/L\) is generated by \(e_1\).  For every \(i\geq2\)
there is an integer \(c_i\) such that \(e_i-c_i e_1\in L\).  Let \(H_j\) be the \(j\)th row of \(H\) and write
\[
 e_i-c_i e_1=\sum_{j=1}^d z_j H_j,\qquad z_j\in\Z.
\]
Since \(H\) is lower triangular, comparison of the coordinates \(d,d-1,
\ldots,i+1\) gives successively \(z_d=z_{d-1}=\cdots=z_{i+1}=0\).
The \(i\)th coordinate gives \(1=z_i h_{ii}\).  Since \(h_{ii}>0\), we have
\(h_{ii}=1\).
\end{proof}

Under the coefficient embedding there is a canonical isomorphism of additive
groups
\[
  \Z^d/L_g\ \simeq\ R/(g)=\Z[x]/(f,g),
\]
and \(e_1\) corresponds to the class of \(1\).

\begin{lemma}\label{lem:finite-ring-local}
Let \(A\) be a finite commutative ring with identity.  The following are
equivalent:
\begin{enumerate}
 \item The additive group of \(A\) is cyclic.
 \item \(A=\Z\cdot1\).
 \item For every prime \(p\), \(\dim_{\F_p}A/pA\leq1\).
\end{enumerate}
\end{lemma}

\begin{proof}
\((2)\Rightarrow(1)\) is immediate.

\((1)\Rightarrow(3)\): If \(A\simeq\Z/n\Z\) as an additive group, then
\[
 A/pA\simeq
 \begin{cases}
  0,&p\nmid n,\\
  \F_p,&p\mid n.
 \end{cases}
\]

\((3)\Rightarrow(2)\): Fix a prime \(p\).  If \(A/pA\ne0\), its identity
\(1+pA\) is nonzero, since \(1\in pA\) would imply \(pA=A\).  Thus
\[
 \dim_{\F_p}A/pA=1,\qquad A/pA=\F_p(1+pA).
\]
The latter equality also holds if \(A/pA=0\).  In particular,
\(A=\Z\cdot1+pA\) for every prime \(p\).  Let \(C=A/(\Z\cdot1)\) as an
additive group.  Then
\[
 C/pC\simeq A/(\Z\cdot1+pA)=0.
\]
If \(C\ne0\), choose a prime \(p\mid\#C\).  By Cauchy's theorem,
\(C[p]=\ker(p:C\to C)\ne0\).  Since \(C\) is finite,
\[
 \#(C/pC)=\frac{\#C}{\#pC}=\#C[p]>1,
\]
a contradiction.  Hence \(C=0\), i.e., \(A=\Z\cdot1\).
\end{proof}

\subsection{The local gcd and rank criteria}

We represent \(g\) by its unique polynomial of degree less than \(d\), allowing
the zero polynomial.  A bar denotes coefficientwise reduction modulo \(p\).
All polynomial gcds over a field are monic.

\begin{theorem}[Local criterion]\label{thm:criterion}
Let \(f\in\Z[x]\) be monic and irreducible of degree \(d\), let \(0\ne g\in R\),
and let \(H\) be the row HNF of \(L_g\).  The following are equivalent:
\begin{enumerate}
  \item \(H\) is simple;
  \item \(\rank_{\F_p}(\overline H)\geq d-1\) for every prime \(p\);
  \item \(\deg\gcd(\overline f,\overline g)\leq1\) in \(\F_p[x]\) for every
        prime \(p\).
\end{enumerate}
More precisely, for every prime \(p\),
\begin{equation}\label{eq:rank-gcd}
 d-\rank_{\F_p}(\overline H)
   =\dim_{\F_p}\bigl(R/(g,p)\bigr)
   =\deg\gcd(\overline f,\overline g).
\end{equation}
\end{theorem}

\begin{proof}
Put \(A=R/(g)\).  Since \((g)\) has full rank, \(A\) is finite.  Reducing the
presentation of its additive group by the rows of \(H\) gives
\[
  \dim_{\F_p}A/pA=d-\rank_{\F_p}(\overline H).
\]
On the other hand,
\[
 A/pA\simeq \F_p[x]/(\overline f,\overline g)
       \simeq \F_p[x]/\bigl(\gcd(\overline f,\overline g)\bigr).
\]
For \(\delta=\gcd(\overline f,\overline g)\), the quotient
\(\F_p[x]/(\delta)\) has dimension \(\deg\delta\) over \(\F_p\), by polynomial
division.  This proves \eqref{eq:rank-gcd}.  By
Lemmas~\ref{lem:simple-cyclic} and \ref{lem:finite-ring-local},
\[
 H\text{ is simple}\quad\Longleftrightarrow\quad A=\Z\cdot1
 \quad\Longleftrightarrow\quad
 \dim_{\F_p}A/pA\leq1\quad\text{for every prime }p.
\]
Combining this with \eqref{eq:rank-gcd} gives the assertion.
\end{proof}

\begin{remark}
Write \(g=\sum_{i=0}^j a_i x^i\) with \(a_j\ne0\) and \(j<d\).  If
\(p\mid a_j\) but \(\overline g\ne0\), then
\[
 \deg\overline g=\max\{i: p\nmid a_i\}<j=\deg g.
\]
Equation~\eqref{eq:rank-gcd} applies in this case as well.  If
\(p\mid a_i\) for all \(0\leq i\leq j\), then \(\overline g=0\),
\(\gcd(\overline f,0)=\overline f\) and \(\rank_{\F_p}(\overline H)=0\).
\end{remark}

\section{Exact local probabilities}\label{sec:local}

Fix a prime \(p\) and factor
\[
  \overline f=\prod_{i=1}^{s_p}q_{p,i}^{e_{p,i}}
  \quad\text{in }\F_p[x],
\]
where the \(q_{p,i}\) are distinct monic irreducibles and
\(r_{p,i}=\deg q_{p,i}\).
Let
\[
  u_p(f)=\#\{i:r_{p,i}=1,\ e_{p,i}=1\},
  \qquad
  v_p(f)=\#\{i:r_{p,i}=1,\ e_{p,i}\geq2\}.
\]

\begin{proposition}[General local factor]\label{prop:general-local}
For \(g\) chosen uniformly among the \(p^d\) polynomials in \(\F_p[x]\) of
degree less than \(d\), including zero,
the probability
\[
  \alpha_p(f)=\Pr\bigl(\deg\gcd(\overline f,g)\leq1\bigr)
\]
is
\begin{equation}\label{eq:general-local}
 \alpha_p(f)=
 \prod_{i=1}^{s_p}(1-p^{-r_{p,i}})
 \left(1+\frac{u_p(f)}{p-1}+\frac{v_p(f)}{p}\right).
\end{equation}
\end{proposition}

\begin{proof}
The degree-\(<d\) representatives are in bijection with
\(\F_p[x]/(\overline f)\).  By the polynomial Chinese remainder theorem, their
components in the rings \(\F_p[x]/(q_{p,i}^{e_{p,i}})\) are independent and
uniform.  The \(i\)th component is a unit with probability
\(1-p^{-r_{p,i}}\).  The gcd is \(1\) precisely when all components are units.

For \(r_{p,i}=1\), we have \(\gcd(\overline f,g)=q_{p,i}\) if and only if
\(q_{p,j}\nmid g\) for \(j\ne i\) and
\(\min(e_{p,i},\val_{q_{p,i}}(g))=1\), where \(\val_q(g)\) denotes
 the multiplicity of \(q\) in \(g\), with
\(\val_q(0)=\infty\). Hence
\[
 \Pr(\gcd(\overline f,g)=q_{p,i})=
 \prod_{j\ne i}(1-p^{-r_{p,j}})
 \begin{cases}
  p^{-1},&e_{p,i}=1,\\
  p^{-1}-p^{-2},&e_{p,i}\geq2.
 \end{cases}
\]
The events \(\gcd(\overline f,g)=1\) and
\(\gcd(\overline f,g)=q_{p,i}\) for \(r_{p,i}=1\) are disjoint and exhaust
\(\deg\gcd(\overline f,g)\leq1\).
Summing their probabilities gives \eqref{eq:general-local}.
\end{proof}

\subsection{Cyclotomic local factors}

Let \(\Phi_m\) be the \(m\)th cyclotomic polynomial, and let \(\varphi\) denote
Euler's totient function.  For \(m\geq1\), write
\[
 d=\deg\Phi_m=\varphi(m),\qquad \rho_m=\rho_{\Phi_m},\qquad
 \alpha_p(m)=\alpha_p(\Phi_m).
\]

For every prime \(p\), write
\[
  m=p^{\nu_p(m)}r_{m,p},\qquad (p,r_{m,p})=1,
\]
where \(\nu_p(m)\) is the \(p\)-adic valuation of \(m\)
(with \(\nu_p(m)=0\) when \(p\nmid m\)), and define
\[
 e_{m,p}=\begin{cases}
       1,&\nu_p(m)=0,\\
       \varphi(p^{\nu_p(m)}),&\nu_p(m)\geq1.
    \end{cases}
\]
If \(r_{m,p}>1\), let \(t_{m,p}=\ord_{r_{m,p}}(p)\) be the multiplicative order
of \(p\) modulo \(r_{m,p}\) and set
\(k_{m,p}=\varphi(r_{m,p})/t_{m,p}\).  If \(r_{m,p}=1\), use the
convention \(t_{m,p}=k_{m,p}=1\).

\begin{lemma}[Cyclotomic factorization modulo \(p\)]\label{lem:cyclo-factor}
With the notation above,
\[
  \overline{\Phi_m}(x)=\prod_{i=1}^{k_{m,p}}q_i(x)^{e_{m,p}},
\]
where the \(q_i\) are distinct monic irreducible polynomials of degree
\(t_{m,p}\).
\end{lemma}

\begin{proof}
Since \((p,r_{m,p})=1\), the polynomial \(x^{r_{m,p}}-1\) is squarefree over
\(\F_p\), and the roots of \(\overline{\Phi_{r_{m,p}}}\) are precisely the
primitive \(r_{m,p}\)th roots of unity in \(\overline{\F}_p\).  If \(\xi\) is
such a root and \(n\geq1\), then the \(n\)th iterate of the Frobenius
\(\sigma:\xi\mapsto\xi^p\) satisfies
\[
 \sigma^n(\xi)=\xi
 \quad\Longleftrightarrow\quad \xi^{p^n-1}=1
 \quad\Longleftrightarrow\quad p^n\equiv1\pmod{r_{m,p}}.
\]
For \(r_{m,p}>1\), the least such \(n\) is
\(t_{m,p}=\ord_{r_{m,p}}(p)\); for \(r_{m,p}=1\), the root
\(\xi=1\) is fixed and \(t_{m,p}=1\). Thus each Frobenius orbit has
\(t_{m,p}\) elements, and the minimal polynomial of each root over \(\F_p\)
has degree \(t_{m,p}\).
Consequently \(\overline{\Phi_{r_{m,p}}}\) is a product of
\(k_{m,p}=\varphi(r_{m,p})/t_{m,p}\) distinct monic irreducible polynomials
of degree \(t_{m,p}\).

For \(\nu_p(m)=0\) each factor has multiplicity one.  For \(\nu_p(m)=1\), the identity
\[
 \Phi_{p r_{m,p}}(x)=\Phi_{r_{m,p}}(x^p)/\Phi_{r_{m,p}}(x)
\]
(valid because \(p\nmid r_{m,p}\)), together with
\(\Phi_{r_{m,p}}(x^p)=\Phi_{r_{m,p}}(x)^p\) in characteristic \(p\), gives
the exponent \(p-1\).
For \(\nu_p(m)>1\), the identity
\[
 \Phi_{p^{\nu_p(m)}r_{m,p}}(x)
 =\Phi_{p^{\nu_p(m)-1}r_{m,p}}(x^p)
\]
and induction multiply the exponent by \(p\) at each step.  The resulting
exponent is \(p^{\nu_p(m)-1}(p-1)=\varphi(p^{\nu_p(m)})\).
The case \(r_{m,p}=1\) is included because \(\Phi_1=x-1\).
\end{proof}

\begin{proposition}[Explicit cyclotomic local factor]\label{prop:cyclo-local}
With \(e_{m,p},t_{m,p},k_{m,p}\) as above,
\begin{equation}\label{eq:alpha-cyclo}
\alpha_p(m)=
\begin{cases}
 (1-p^{-t_{m,p}})^{k_{m,p}},
     &t_{m,p}\geq2,\\[1mm]
 (1-p^{-1})^{k_{m,p}}
 \left(1+\dfrac{k_{m,p}}{p-1}\right),
     &t_{m,p}=1,\ e_{m,p}=1,\\[3mm]
 (1-p^{-1})^{k_{m,p}}
 \left(1+\dfrac{k_{m,p}}{p}\right),
     &t_{m,p}=1,\ e_{m,p}\geq2.
\end{cases}
\end{equation}
\end{proposition}

\begin{proof}
Insert the factorization of Lemma~\ref{lem:cyclo-factor} into
Proposition~\ref{prop:general-local}.  If \(t_{m,p}\geq2\) there are no linear
factors.  If \(t_{m,p}=1\), all \(k_{m,p}\) factors are linear and are simple
when \(e_{m,p}=1\) and repeated when \(e_{m,p}\geq2\).
\end{proof}

\begin{remark}\label{rem:exception}
At \(p=2\), both \(m=2\) and \(m=4\) have
\(t_{m,2}=k_{m,2}=1\).  For \(m=2\) the linear
factor has multiplicity one and \(\alpha_2(2)=1\).  For \(m=4\) it has
multiplicity two and \(\alpha_2(4)=3/4\).
\end{remark}

\section{The global density}\label{sec:global}

We use the geometric sieve of Ekedahl~\cite{Ekedahl1991} in the following
form, which follows from Poonen's lemma on coprime polynomial values
\cite[Lemma~5.1]{Poonen2003}.

\begin{lemma}[Codimension-two large-prime sieve]\label{lem:large-prime}
Let \(Z\subseteq\A^N_{\Z}\) be a closed subscheme whose generic fiber has
codimension at least two. For positive integers \(X,Y\), set
\[
 T_{X,Y}(Z)=\{\mathbf a\in[-X,X]^N\cap\Z^N:\exists\text{ prime }p>Y,\ \mathbf a\bmod p\in Z(\F_p)\}.
\]
Then
\begin{equation}\label{eq:large-prime}
 \lim_{Y\to\infty}\limsup_{X\to\infty}
 \frac{\#T_{X,Y}(Z)}{(2X+1)^N}=0.
\end{equation}
\end{lemma}

\begin{proof}
Let \(I\subseteq\Z[z_1,\ldots,z_N]\) be a defining ideal of \(Z\).  Since
\(Z_{\Q}\) has codimension at least two, prime avoidance supplies
\(F,G\in I\) whose images are relatively prime in
\(\Q[z_1,\ldots,z_N]\): choose a nonzero \(F\in I\) and then choose \(G\in I\)
outside the finitely many height-one primes generated by the irreducible
factors of \(F\).  (If necessary, first make these choices in \(I\otimes\Q\) and
clear denominators.)  Therefore reduction into \(Z(\F_p)\) implies
\(p\mid F(\mathbf a)\) and \(p\mid G(\mathbf a)\).  For each
\(\boldsymbol\varepsilon\in\{\pm1\}^N\) apply that lemma to
\[
 F(\varepsilon_1 z_1,\ldots,\varepsilon_N z_N)
\quad\text{and}\quad
 G(\varepsilon_1 z_1,\ldots,\varepsilon_N z_N).
\]
By \cite[Lemma~5.1]{Poonen2003}, for each \(\boldsymbol\varepsilon\),
\[
 \lim_{Y\to\infty}\limsup_{X\to\infty}\frac{1}{X^N}
 \#\{\mathbf z\in[1,X]^N\cap\Z^N:\exists\text{ prime }p>Y,\quad
 p\mid F(\boldsymbol\varepsilon\mathbf z),G(\boldsymbol\varepsilon\mathbf z)\}=0,
\]
where \(\boldsymbol\varepsilon\mathbf z=(\varepsilon_1z_1,\ldots,\varepsilon_Nz_N)\).
Summing over the \(2^N\) orthants proves \eqref{eq:large-prime}, since the
coordinate hyperplanes contain \(O_N(X^{N-1})\) points in the box.
\end{proof}

\subsection{The bad locus has codimension two}

Assume \(d\geq2\).  Let \(a_0,\ldots,a_{d-1}\) be independent variables and let
\(M(\mathbf a)\) be the multiplication matrix of
\(g_{\mathbf a}=\sum a_i x^i\) on \(\Z[x]/(f)\).  Let
\(Z_f\subseteq\A^d_{\Z}\) be the determinantal subscheme defined by all
\((d-1)\times(d-1)\) minors of \(M(\mathbf a)\).

\begin{lemma}\label{lem:bad-locus}
For \(\mathbf a\in\Z^d\) and every prime \(p\),
\[
 \mathbf a\bmod p\in Z_f(\F_p)
 \quad\Longleftrightarrow\quad
 \deg\gcd(\overline f,\overline{g_{\mathbf a}})\geq2.
\]
Moreover, \((Z_f)_{\Q}\) has pure codimension two.
\end{lemma}

\begin{proof}
Put \(\delta=\gcd(\overline f,\overline{g_{\mathbf a}})\) and write
\(\overline f=\delta f_1\) and
\(\overline{g_{\mathbf a}}=\delta g_1\), with \((f_1,g_1)=1\).  A class \(h\) is in
the kernel of multiplication by \(\overline{g_{\mathbf a}}\) on
\(\F_p[x]/(\overline f)\) exactly when \(f_1\mid h\).  The kernel therefore has
dimension \(\deg\delta\), and
\[
\rank_{\F_p}\overline{M(\mathbf a)}=d-\deg\delta.
\]
Consequently the \((d-1)\)-minors vanish exactly when
\(\deg\delta\geq2\).

For the codimension assertion, extend scalars to a splitting field \(K\) of
\(f\).  Since characteristic zero is perfect and \(f\) is irreducible, its roots
\(\theta_1,\ldots,\theta_d\) are distinct.  Evaluation gives
\[
 K[x]/(f)\simeq K^d,
 \qquad h\longmapsto(h(\theta_1),\ldots,h(\theta_d)).
\]
Put \(y_i=g_{\mathbf a}(\theta_i)\) for \(1\leq i\leq d\). The map
\(\mathbf a\mapsto(y_1,\ldots,y_d)\) is a linear isomorphism since its
Vandermonde determinant is \(\prod_{i<j}(\theta_j-\theta_i)\ne0\).
In the evaluation basis the multiplication matrix is
\(\operatorname{diag}(y_1,\ldots,y_d)\). By the Cauchy--Binet formula, the
ideal generated by its \((d-1)\)-minors is unchanged by invertible row and
column operations. Hence the defining ideal of
\((Z_f)_K\) is
\[
 \left(\prod_{j\ne i}y_j:1\leq i\leq d\right)
 =\bigcap_{1\leq i<j\leq d}(y_i,y_j).
\]
Indeed, a monomial belongs to every \((y_i,y_j)\) if and only if it is
divisible by at least \(d-1\) distinct variables. Thus the irreducible
components of \((Z_f)_K\) are the linear subspaces \(V(y_i,y_j)\) for \(i<j\),
each of dimension \(d-2\). The projection \((Z_f)_K\to (Z_f)_{\Q}\) is finite
and surjective. Every irreducible component \(C\) of \((Z_f)_{\Q}\) is the
image of an irreducible component \(C'\) of \((Z_f)_K\) under this projection.
Since \(C'\to C\) is finite and dominant, \(\dim C=\dim C'=d-2\).
\end{proof}

\subsection{Euler product theorem}

\begin{theorem}[Density for an irreducible polynomial]\label{thm:general-density}
Let \(f\in\Z[x]\) be monic and irreducible of degree \(d\).  The density of
nonzero generators \(g\in\Z[x]/(f)\) for which \(L_g\) has simple HNF exists
and is given by
\[
  \rho_f=\prod_{p\ \mathrm{prime}}\alpha_p(f),
\]
where \(\alpha_p(f)\) is given by \eqref{eq:general-local}.  The product
converges to a positive real number.  When \(d=1\), every HNF is simple and
\(\rho_f=1\).
\end{theorem}

\begin{proof}
Assume \(d\geq2\).  For a fixed \(Y\), the Chinese remainder theorem and
equidistribution of a growing integer box in every fixed residue class give
\begin{align*}
 &\lim_{X\to\infty}\frac{1}{(2X+1)^d}
 \#\{\mathbf a\in\cB_X:
       \deg\gcd(\overline f,\overline{g_{\mathbf a}})\leq1
       \text{ for every }p\leq Y\}\\
 &\hspace{45mm}=\prod_{p\leq Y}\alpha_p(f).
\end{align*}
Let \(A\) be the set of vectors satisfying the local criterion at every
prime, \(A_Y\) the set satisfying it for \(p\leq Y\), and \(T_Y\) the set where
it fails for some \(p>Y\).  By Lemma~\ref{lem:bad-locus}, \(T_Y\) consists
of the vectors reducing into \(Z_f(\F_p)\) for some \(p>Y\).  For a set
\(S\subseteq\Z^d\), write
\[
 D_X(S)=\frac{\#(S\cap\cB_X)}{(2X+1)^d},
 \qquad
 P_Y=\prod_{p\leq Y}\alpha_p(f),
 \qquad
 \eta_Y=\limsup_{X\to\infty}D_X(T_Y).
\]
Since \(A=A_Y\setminus T_Y\), the finite-prime limit
above gives
\[
 P_Y-\eta_Y
 \leq \liminf_{X\to\infty}D_X(A)
 \leq \limsup_{X\to\infty}D_X(A)
 \leq P_Y.
\]
The numbers \(P_Y\) decrease to a limit, while
Lemma~\ref{lem:large-prime} gives \(\eta_Y\to0\).  Letting \(Y\to\infty\)
therefore proves that the density exists and equals the Euler product.
By Theorem~\ref{thm:criterion}, \(A\) consists of the nonzero coefficient
vectors \(\mathbf a\) for which \(L_{g_{\mathbf a}}\) has simple HNF.

For \(p\) outside the finite set of prime divisors of the discriminant of \(f\),
\(\overline f\) is squarefree. Identify \(\F_p^d\) with the polynomials of
degree less than \(d\) (including zero), and for each \(h\mid\overline f\) write
\(V_p(h)=\{g\in\F_p^d:h\mid g\}\). By Lemma~\ref{lem:bad-locus},
\[
 \begin{aligned}
 Z_f(\F_p)&=\{g\in\F_p^d:\deg\gcd(\overline f,g)\geq2\}\\
 &=\left(\bigcup_{\substack{1\leq i\leq s_p\\r_{p,i}\geq2}}V_p(q_{p,i})\right)
 \cup\left(\bigcup_{\substack{1\leq i<j\leq s_p\\r_{p,i}=r_{p,j}=1}}
 V_p(q_{p,i}q_{p,j})\right).
 \end{aligned}
\]
Since the probabilities of these events are \(p^{-r_{p,i}}\) and \(p^{-2}\),
respectively, and \(s_p\leq d\), we obtain
\[
  0\leq1-\alpha_p(f)\leq \frac{d+\binom{d}{2}}{p^2}.
\]
Thus \(\sum_p(1-\alpha_p(f))<\infty\).  Every \(\alpha_p(f)\) is positive (the
class \(g=1\) is locally good).  Moreover \(\alpha_p(f)\to1\), and for all
sufficiently large \(p\),
\(-\log\alpha_p(f)\leq2(1-\alpha_p(f))\).  Hence
\(\sum_p|\log\alpha_p(f)|<\infty\), so the Euler product converges to a positive
number.  Finally, excluding the single vector \(\mathbf a=0\) does not alter
the density.
\end{proof}

\begin{corollary}[Cyclotomic density]\label{cor:cyclo-density}
For \(f=\Phi_m\) with \(m\geq1\), the density \(\rho_m\) of nonzero generators
\(g\in\Z[x]/(\Phi_m)\) for which \(L_g\) has simple HNF is
\[
  \rho_m=\prod_{p\ \mathrm{prime}}\alpha_p(m),
\]
where the three explicit alternatives for \(\alpha_p(m)\) are given in
\eqref{eq:alpha-cyclo}.  This product is absolutely convergent and positive.
\end{corollary}

\begin{proof}
Combine Theorem~\ref{thm:general-density} with
Proposition~\ref{prop:cyclo-local}.  One can also see convergence directly.
For \(p\nmid m\), put \(d=\varphi(m)\).  If \(t_{m,p}=1\), a failure requires
at least two of the \(d\) linear components to vanish, so
\[
  1-\alpha_p(m)\leq\binom{d}{2}p^{-2}.
\]
If \(t_{m,p}\geq2\), a union bound over the \(k_{m,p}=d/t_{m,p}\)
irreducible factors gives
\[
  1-\alpha_p(m)\leq k_{m,p}p^{-t_{m,p}}\leq\frac d{2p^2}.
\]
The primes dividing \(m\) form a finite set.
\end{proof}

\section{Relation with the Dedekind zeta function}
\label{sec:dedekind-zeta}

Write \(K_m=\Q(\zeta_m)\), where \(\zeta_m\) is a primitive \(m\)th root of unity,
and put \(d=\varphi(m)\).  We use \(\zeta(s)\) for the Riemann zeta function
and \(\zeta_{K_m}(s)\) for the Dedekind zeta function of \(K_m\).  For each
prime \(p\), write \(m=p^{\nu_p(m)}r_{m,p}\) with \((p,r_{m,p})=1\), where
\(\nu_p(m)\) is the \(p\)-adic valuation of \(m\)
(with \(\nu_p(m)=0\) when \(p\nmid m\)), and put
\(e_{m,p}=\varphi(p^{\nu_p(m)})\) (including \(\nu_p(m)=0\)). Let
\(t_{m,p}=\ord_{r_{m,p}}(p)\) and
\(k_{m,p}=\varphi(r_{m,p})/t_{m,p}\) if \(r_{m,p}>1\), and
\(t_{m,p}=k_{m,p}=1\) otherwise, as in
Lemma~\ref{lem:cyclo-factor}.  The local Dedekind factor is
\[
 \zeta_{K_m,p}(s)=\prod_{\mathfrak p\mid p}
 \bigl(1-(\mathrm N\mathfrak p)^{-s}\bigr)^{-1}
 \qquad(\operatorname{Re}s>1),
\]
where \(\mathrm N\mathfrak p=\#(\mathcal O_{K_m}/\mathfrak p)\).

\begin{proposition}[Local comparison]\label{prop:local-zeta-comparison}
For every rational prime \(p\),
\begin{equation}\label{eq:local-dedekind-factor}
 \zeta_{K_m,p}(s)=(1-p^{-t_{m,p}s})^{-k_{m,p}}.
\end{equation}
Moreover,
\begin{equation}\label{eq:alpha-local-zeta}
 \alpha_p(m)=\zeta_{K_m,p}(1)^{-1}\beta_{p,m},
\end{equation}
where
\[
 \beta_{p,m}=
 \begin{cases}
  1,&t_{m,p}\geq2,\\[1mm]
  1+\dfrac{k_{m,p}}{p-1},&t_{m,p}=1,\ e_{m,p}=1,\\[3mm]
  1+\dfrac{k_{m,p}}{p},&t_{m,p}=1,\ e_{m,p}\geq2.
 \end{cases}
\]
\end{proposition}

\begin{proof}
The ring of integers of \(K_m\) is \(\Z[\zeta_m]\)
\cite[Chapter~2]{Washington1997}.  By
Lemma~\ref{lem:cyclo-factor} and the Dedekind factorization theorem,
\[
 p\mathcal O_{K_m}=\prod_{i=1}^{k_{m,p}}\mathfrak p_i^{e_{m,p}},
 \qquad
 \mathcal O_{K_m}/\mathfrak p_i\simeq\F_{p^{t_{m,p}}}.
\]
Each of the \(k_{m,p}\) primes above \(p\) has norm \(p^{t_{m,p}}\), giving
\eqref{eq:local-dedekind-factor}.  At \(s=1\), comparison with
\eqref{eq:alpha-cyclo} gives \eqref{eq:alpha-local-zeta}.
\end{proof}

The finite correction includes every prime dividing \(m\), even an
unramified prime such as \(2\) when \(\nu_2(m)=1\).  Put
\begin{equation}\label{eq:finite-exceptional-correction}
 R_m=\prod_{p\mid m}\beta_{p,m}
 =\prod_{\substack{p\mid m\\t_{m,p}=1,\ e_{m,p}=1}}
       \left(1+\frac{k_{m,p}}{p-1}\right)
  \prod_{\substack{p\mid m\\t_{m,p}=1,\ e_{m,p}\geq2}}
       \left(1+\frac{k_{m,p}}{p}\right).
\end{equation}
Primes \(p\mid m\) with \(t_{m,p}\geq2\) contribute \(1\) to this product.

For \(p\nmid m\), we have \(e_{m,p}=1\) and
\(k_{m,p}=d/t_{m,p}\).  Here \(t_{m,p}\) is the
multiplicative order of \(p\) modulo \(m\), with \(t_{m,p}=1\) for \(m=1\).
Thus \(t_{m,p}=1\) precisely when
\(p\equiv1\pmod m\).  Let
\[
 \mathcal P_m=\{p:p\nmid m,\ p\equiv1\pmod m\}
\]
and, initially for \(\operatorname{Re}s>1\), put
\begin{equation}\label{eq:split-prime-product}
 H_m(s)=\prod_{p\in\mathcal P_m}
       \left(1+\frac{d}{p^s-1}\right),
 \qquad
 \mathcal A_m(s)=\frac{H_m(s)}{\zeta(s)}.
\end{equation}
The first product converges absolutely in this half-plane.

\begin{theorem}[Cyclotomic density and the zeta residue]
\label{thm:dedekind-zeta-density}
The function \(\mathcal A_m(s)\) has a holomorphic, nonvanishing continuation
to a neighborhood of \(s=1\).  If
\[
 \kappa_m=\Res_{s=1}\zeta_{K_m}(s)>0,
\]
then
\begin{align}
 \rho_m
 &=R_m\lim_{s\to1^+}\frac{H_m(s)}{\zeta_{K_m}(s)}
 \notag\\
 &=R_m\mathcal A_m(1)
       \lim_{s\to1^+}\frac{\zeta(s)}{\zeta_{K_m}(s)}
 =\frac{R_m\mathcal A_m(1)}{\kappa_m}.
 \label{eq:rho-zeta-residue}
\end{align}
Equivalently,
\[
 \rho_m=\frac{R_m}{\kappa_m}
 \lim_{s\to1^+}(s-1)H_m(s).
\]
All limits in these formulas are finite and strictly positive.
\end{theorem}

\begin{proof}
For \(\operatorname{Re}s>1\) write
\(B_m(s)=H_m(s)/\zeta_{K_m}(s)\) and
\(x=p^{-s}\).  By \eqref{eq:local-dedekind-factor} and
\eqref{eq:split-prime-product}, its Euler factor at \(p\) is
\[
 B_{m,p}(s)=
 \begin{cases}
  (1-x^{t_{m,p}})^{k_{m,p}},
      & p\mid m\ \text{or}\ t_{m,p}\geq2,\\
  (1-x)^{d-1}(1+(d-1)x),
      & p\nmid m,\ t_{m,p}=1 .
 \end{cases}
\]
In the second case the coefficient of \(x\) vanishes.  Thus for every
\(p\nmid m\), we have
\(B_{m,p}(s)=1+O_d(p^{-2\operatorname{Re}s})\).
Since for every \(\sigma>1/2\),
\[
 \sum_{p\nmid m}\sup_{\operatorname{Re}s\geq\sigma}|B_{m,p}(s)-1|
 \ll_d\sum_p p^{-2\sigma}<\infty,
\]
the product \(\prod_p B_{m,p}(s)\) converges locally uniformly on
\(\operatorname{Re}s>1/2\) and defines a holomorphic continuation of \(B_m\)
there.  At \(s=1\) all its factors are positive.  Equations
\eqref{eq:alpha-local-zeta} and \eqref{eq:finite-exceptional-correction} give
\[
 B_m(1)=\prod_p B_{m,p}(1)=\rho_m/R_m>0.
\]
Both \(\zeta(s)\) and \(\zeta_{K_m}(s)\) have simple poles at \(1\), with residues
\(1\) and \(\kappa_m\), respectively \cite[Chapter~VII, \S5]{Neukirch1999}.
Hence their ratio \(\zeta_{K_m}(s)/\zeta(s)\) extends holomorphically across
\(1\) with value \(\kappa_m\).  Since
\(\mathcal A_m(s)=B_m(s)\zeta_{K_m}(s)/\zeta(s)\), it follows that
\(\mathcal A_m(1)=\kappa_m\rho_m/R_m>0\); hence \(\mathcal A_m\) is nonvanishing
in a neighborhood of \(1\). Finally,
\((s-1)H_m(s)=(s-1)\zeta(s)\mathcal A_m(s)\) tends to \(\mathcal A_m(1)\).
\end{proof}

This completes the proof of Theorem~\ref{thm:main}.

The same constant has an expression in terms of Dirichlet \(L\)-values.
In a sufficiently small simply connected neighborhood \(U\) of \(1\) in
\(\operatorname{Re}s>1/2\), put
\[
 E_m(s)=\sum_{p\nmid m}\log B_{m,p}(s).
\]
For all sufficiently large \(p\), use the power series for \(\log(1+z)\)
with \(z=B_{m,p}(s)-1\). For the finitely many remaining \(p\), shrink \(U\)
so that \(B_{m,p}\) has no zero on \(U\) and choose the logarithm real at \(1\).
Since \(\log B_{m,p}(s)=O_d(p^{-2\operatorname{Re}s})\) for large \(p\),
the series converges locally uniformly on \(U\). Thus \(E_m\) is holomorphic
on \(U\). Let \(\mathcal X_m\) be the group
of Dirichlet characters modulo \(m\), extended by zero on integers not coprime
to \(m\).  For \(p\nmid m\), the values \(\chi(p)\) as \(\chi\) runs through
\(\mathcal X_m\) are the \(t_{m,p}\)th roots of unity, each with multiplicity
\(k_{m,p}\), by restriction to the subgroup generated by \(p\) modulo \(m\).
Consequently,
\[
 \prod_{\chi\in\mathcal X_m}(1-\chi(p)X)
 =(1-X^{t_{m,p}})^{k_{m,p}}.
\]
At \(p\mid m\) all \(\chi(p)\) vanish. In particular,
\(\sum_{\chi\in\mathcal X_m}\chi(p)
 =d\,\mathbf1_{\{p\in\mathcal P_m\}}\).
Expanding the logarithms of the local factors, for real \(s>1\) in \(U\),
\[
 \begin{aligned}
 E_m(s)={}&\sum_{p\in\mathcal P_m}
 \left(\log\left(1+\frac{d}{p^s-1}\right)-dp^{-s}\right)\\
 &-\sum_{\chi\in\mathcal X_m}\sum_p\sum_{j\geq2}
       \frac{\chi(p)^j}{j p^{j s}}.
 \end{aligned}
\]
The identity holds throughout \(U\) by holomorphic continuation, with the
logarithms chosen real at \(s=1\). Comparing Euler factors for real \(s>1\)
in \(U\) gives
\[
 \begin{aligned}
 \prod_{\chi\in\mathcal X_m}L(s,\chi)
 &=\zeta_{K_m}(s)\prod_{p\mid m}
   (1-p^{-t_{m,p}s})^{k_{m,p}},\\
 H_m(s)&=e^{E_m(s)}\prod_{\chi\in\mathcal X_m}L(s,\chi).
 \end{aligned}
\]
The nonprincipal \(L(s,\chi)\) are holomorphic at \(s=1\)
\cite[Chapter~4]{Washington1997}, and the principal character \(\chi_0\) has
\(L(s,\chi_0)=\zeta(s)\prod_{p\mid m}(1-p^{-s})\).
Dividing the second identity by \(\zeta(s)\) and letting \(s\to1^+\) gives
\[
 \mathcal A_m(1)=\exp(E_m(1))
 \prod_{p\mid m}(1-p^{-1})
 \prod_{\substack{\chi\in\mathcal X_m\\\chi\ne\chi_0}}L(1,\chi).
\]
Also, \(B_{m,p}(1)=\alpha_p(m)\) at \(p\nmid m\), so
\[
 \rho_m=\exp(E_m(1))\prod_{p\mid m}\alpha_p(m).
\]
The analytic class number formula \cite[Chapter~VII, \S5]{Neukirch1999}
expresses the residue in \eqref{eq:rho-zeta-residue} as
\[
 \kappa_m=
 \frac{2^{r_1}(2\pi)^{r_2}h_{K_m}\operatorname{Reg}_{K_m}}
      {w_{K_m}\sqrt{|D_{K_m}|}},
\]
where \(r_1\) and \(r_2\) count real embeddings and conjugate pairs of complex
embeddings of \(K_m\), respectively.  Here \(h_{K_m}\) is the class number,
\(\operatorname{Reg}_{K_m}\) the regulator, \(w_{K_m}\) the number of roots of
unity, and \(D_{K_m}\) the field discriminant.

\begin{remark}[The cases \(m=1\) and \(m=2\)]\label{rem:zeta-small-m}
For \(m=1\), one has \(K_1=\Q\), \(H_1(s)=\zeta(s)\),
\(R_1=\mathcal A_1(1)=\kappa_1=1\), and hence \(\rho_1=1\).  For \(m=2\), one
again has \(K_2=\Q\), but
\[
 H_2(s)=\prod_{p\text{ odd}}(1-p^{-s})^{-1}
       =\zeta(s)(1-2^{-s}),
 \qquad \mathcal A_2(1)=\frac12.
\]
At the exceptional prime \(p=2\), one has
\(e_{2,2}=t_{2,2}=k_{2,2}=1\) and \(R_2=2\).
Thus \eqref{eq:rho-zeta-residue} gives
\(\rho_2=2\cdot(1/2)=1\).
\end{remark}

\section{Examples and numerical bounds}\label{sec:numerics}

For any monic irreducible quadratic \(f\), write \(g=a+bx\).  A gcd of degree
two modulo \(p\) occurs exactly when \(\overline g=0\), that is, when \(p\)
divides both \(a\) and \(b\).  Thus \(L_g\) has simple HNF for a nonzero pair
\((a,b)\) exactly when \(\gcd(a,b)=1\), and
\[
 \rho_f=\prod_p(1-p^{-2})=\frac{1}{\zeta(2)}=\frac{6}{\pi^2}.
\]
This accounts for the equal entries at \(m=3,4,6\) in Table~\ref{tab:numerics}.

For \(m=2^a\) with \(a\geq2\), the ramified prime \(p=2\) has
\(r_{m,2}=1\), \(k_{m,2}=t_{m,2}=1\), and
\(e_{m,2}=\varphi(2^a)\geq2\).  Therefore
\begin{equation}\label{eq:three-quarters}
  \alpha_2(2^a)=\left(1-\frac12\right)
                    \left(1+\frac12\right)=\frac34.
\end{equation}
Zhang, Liu and Lin~\cite{ZhangLiuLin2017} observed a frequency near
\(75\%\) in their two-power experiments.  Formula~\eqref{eq:three-quarters}
gives the local probability at \(2\).  The global density is
\(\rho_{2^a}=\tfrac34\prod_{p>2}\alpha_p(2^a)\).  For example, \(a=2\) gives
the quadratic density \(6/\pi^2\) above.

To bound the tail of the product, let
\[
 P_B(m)=\prod_{p\leq B}\alpha_p(m),\qquad
 C_d=\max\left\{\binom{d}{2},\frac d2\right\},\quad d=\varphi(m).
\]
If the integer \(B>1\) exceeds every prime divisor of \(m\) and
\(C_d/p^2\leq1/2\) for \(p>B\), the estimates in the proof of
Corollary~\ref{cor:cyclo-density} imply
\[
 P_B(m)\exp\left(-\frac{2C_d}{B-1}\right)
 \leq \rho_m\leq P_B(m).
\]
Indeed, \(-\log(1-u)\leq2u\) for \(0\leq u\leq1/2\) and
\(\sum_{n>B}n^{-2}<1/(B-1)\).

For Table~\ref{tab:numerics}, take \(B=10^6\) and \(S=10^{36}\).  Starting with
\(L=U=S\), update the two integers at each successive prime \(p\leq B\) by
\[
 L\gets\lfloor L\alpha_p(m)\rfloor,\qquad
 U\gets\lceil U\alpha_p(m)\rceil,
\]
using the rational factors in \eqref{eq:alpha-cyclo}.  Then
\(L/S\leq P_B(m)\leq U/S\).  With \(z=2C_d/(B-1)\), the inequality
\(e^{-z}\geq1-z+z^2/2-z^3/6\) gives the rational endpoints
\((L/S)(1-z+z^2/2-z^3/6)\) and \(U/S\).  We round the lower endpoint down
and the upper endpoint up to eight decimal places.

\begin{table}[ht]
\centering
\caption{Outward-rounded enclosures obtained from primes \(p\leq10^6\).}
\label{tab:numerics}
\begin{tabular}{@{}rrc@{}}
\toprule
\(m\) & \(\varphi(m)\) & outward-rounded interval for \(\rho_m\) \\
\midrule
3  & 2 & \([0.60792592,\ 0.60792715]\) \\
4  & 2 & \([0.60792592,\ 0.60792715]\) \\
5  & 4 & \([0.82875156,\ 0.82876152]\) \\
6  & 2 & \([0.60792592,\ 0.60792715]\) \\
8  & 4 & \([0.48412184,\ 0.48412766]\) \\
9  & 6 & \([0.81192974,\ 0.81195411]\) \\
12 & 4 & \([0.53959316,\ 0.53959964]\) \\
16 & 8 & \([0.60200577,\ 0.60203949]\) \\
\bottomrule
\end{tabular}
\end{table}

\section{Conclusion}

For a fixed monogenic order, the degrees and multiplicities of the factors
of \(f\) modulo \(p\) determine the local probability in \eqref{eq:general-local}.
The gcd of \(\overline f\) and a locally admissible \(\overline g\) is either
\(1\) or a monic linear polynomial.  For \(f=\Phi_m\), the same
distinction gives the finite correction at primes dividing \(m\) in
\eqref{eq:rho-zeta-residue}.


\begin{thebibliography}{99}

\bibitem{Ekedahl1991}
T.~Ekedahl,
\newblock An infinite version of the Chinese remainder theorem,
\newblock \emph{Comment. Math. Univ. St. Paul.} \textbf{40} (1991), no.~1,
53--59.

\bibitem{HuPanLiuChen2016}
G.~Hu, Y.~Pan, R.~Liu, and Y.~Chen,
\newblock On random nonsingular Hermite normal form,
\newblock \emph{J. Number Theory} \textbf{164} (2016), 66--86.

\bibitem{Maze2011}
G.~Maze,
\newblock Natural density distribution of Hermite normal forms of integer
matrices,
\newblock \emph{J. Number Theory} \textbf{131} (2011), no.~12, 2398--2408.

\bibitem{Neukirch1999}
J.~Neukirch,
\newblock \emph{Algebraic Number Theory},
\newblock Grundlehren der mathematischen Wissenschaften, vol.~322,
Springer-Verlag, Berlin, 1999.

\bibitem{Poonen2003}
B.~Poonen,
\newblock Squarefree values of multivariable polynomials,
\newblock \emph{Duke Math. J.} \textbf{118} (2003), no.~2, 353--373.

\bibitem{SchollSmart2011}
P.~Scholl and N.~P.~Smart,
\newblock Improved key generation for Gentry's fully homomorphic encryption
scheme,
\newblock in \emph{Cryptography and Coding}, Lecture Notes in Computer
Science, vol.~7089, Springer, 2011, 10--22.

\bibitem{Wang2023}
C.~Wang,
\newblock On correspondence between roots of polynomial congruences and degree
one ideals,
\newblock \emph{Bull. Math. Soc. Sci. Math. Roumanie (N.S.)}
\textbf{66(114)} (2023), no.~3, 355--359.

\bibitem{WangStanley2017}
Y.~Wang and R.~P.~Stanley,
\newblock The Smith normal form distribution of a random integer matrix,
\newblock \emph{SIAM J. Discrete Math.} \textbf{31} (2017), no.~3, 2247--2268.

\bibitem{Washington1997}
L.~C.~Washington,
\newblock \emph{Introduction to Cyclotomic Fields}, second ed.,
\newblock Graduate Texts in Mathematics, vol.~83, Springer-Verlag,
New York, 1997.

\bibitem{Welsh2022}
M.~Welsh,
\newblock Parametrizing roots of polynomial congruences,
\newblock \emph{Algebra Number Theory} \textbf{16} (2022), no.~4, 881--918.

\bibitem{ZhangLiuLin2017}
Y.~Zhang, R.~Liu, and D.~Lin,
\newblock Improved key generation algorithm for Gentry's fully homomorphic
encryption scheme,
\newblock in \emph{Information Security and Cryptology -- ICISC 2017},
Lecture Notes in Computer Science, vol.~10779, Springer, 2018, 93--111.

\end{thebibliography}
\end{document}